\documentclass[a4paper,11pt]{amsart}
\usepackage[T1]{fontenc}
\usepackage[utf8]{inputenc}
\usepackage{lmodern}
\usepackage[left=25mm,right=25mm,top=23mm,bottom=23mm]{geometry}
\usepackage{amsmath,amssymb,amsthm}
\IfFileExists{needspace.sty}{\usepackage{needspace}}{\newcommand{\Needspace}[1]{\par}}
\usepackage{tikz}
\usetikzlibrary{arrows}
\usepackage{hyperref}
\definecolor{normalp}{RGB}{32,86,137}
\definecolor{normalq}{RGB}{173,92,22}
\hypersetup{hidelinks,pdftitle={Rigidity of closed proper Dupin hypersurfaces under monotone curvature relations}}
\numberwithin{equation}{section}
\theoremstyle{plain}
\newtheorem{theorem}{Theorem}[section]
\newtheorem{lemma}[theorem]{Lemma}

\newtheorem{corollary}[theorem]{Corollary}

\theoremstyle{remark}
\newtheorem{remark}[theorem]{Remark}

\newcommand{\id}{\mathrm{Id}}

\title[RIGIDITY OF PROPER DUPIN HYPERSURFACES]{CLOSED PROPER DUPIN HYPERSURFACES IN SPHERES WITH
	CONSTANT MEAN CURVATURE}
\thanks{This work was partially supported by the
	NSFC (No.~12371048), Nankai Zhide Foundation and the Fundamental Research Funds for the Central Universities.}
\date{}
\begin{document}
\begin{abstract}
	We prove that a closed, embedded proper Dupin hypersurface
	in a sphere is isoparametric if its principal curvatures
	satisfy a certain condition, for example, with constant
	mean curvature, or with constant trace of an odd power
	of the shape operator. This improves upon the
	corresponding results of Reiko Miyaoka
	on Chern's conjecture in the Dupin case.
\end{abstract}
\author[Z. Z. Tang]{Zizhou Tang}
\address{Chern Institute of Mathematics and LPMC,
	Nankai University, Tianjin 300071, P. R. China}
\email{zztang@nankai.edu.cn}

\author[Y. Tao]{Ya Tao $^{*}$}
\address{Chern Institute of Mathematics and LPMC,
	Nankai University, Tianjin 300071, P. R. China}
\email{tao-ya@mail.nankai.edu.cn}
\thanks{$^{*}$Corresponding author.}

\author[Y. Zhou]{Yi Zhou}
\address{School of Mathematical Sciences, Laboratory of Mathematics and Complex Systems, Beijing Normal University, Beijing 100875, P. R. China}
\email{yizhou@bnu.edu.cn}

\maketitle

\section{Introduction}

An oriented hypersurface $M$ is called Dupin if every principal curvature is constant along the corresponding curvature surfaces, 
and proper Dupin if, in addition, the number $g$ of distinct principal curvatures is constant on $M$.
In real space forms, proper Dupin hypersurfaces can be regarded as a generalization of isoparametric hypersurfaces, which are characterized by constant principal curvatures.

The study of proper Dupin hypersurfaces is closely related to the theory of isoparametric hypersurfaces.
For compact, connected, embedded proper Dupin hypersurfaces in spheres, 
the celebrated result of Thorbergsson \cite{Thorbergsson} states that the number $g$ can only be $1,2,3,4$ or $6$, 
the same restriction that M\"unzner \cite{Munzner} had established for isoparametric hypersurfaces.
Moreover, for the cases $g\leq3$, every compact, connected proper Dupin hypersurface $M^n\subset\mathbb{S}^{n+1}$ is Lie equivalent to an isoparametric hypersurface \cite{CecilRyan1978-2, Miyaoka1984}.
Although remarkable counterexamples for the cases
$g=4,6$ were constructed by Miyaoka and Ozawa
\cite{MiyaokaOzawa1989} and by Pinkall and Thorbergsson
\cite{PinkallThorbergsson1989}, the same conclusion
is still conjectured to hold under the additional
assumption of constant Lie curvatures
\cite{CecilChiJensen2007}.

In contrast to the Lie equivalence, 
we are also interested in the curvature conditions that suffice for a proper Dupin hypersurface to be isoparametric. Miyaoka obtained many valuable results on proper Dupin hypersurfaces (see, for example, \cite{Miyaoka1984, Miyaoka1989, MiyaokaOzawa1989}).
In recent work \cite{Miyaoka}, Miyaoka proved that a closed, embedded proper Dupin hypersurface of constant mean curvature in the unit sphere is isoparametric for the case $g=3$.
Moreover, the same conclusion was obtained under the additional assumption of constant scalar curvature or constant Lie curvature for the case $g=4$, and of constant Lie curvatures for the case $g=6$.
In this paper, we remove these additional assumptions and show that the mean curvature can be replaced by a more general function
of the principal curvatures.
Specifically, our main result is the following rigidity theorem.

\begin{theorem}\label{thm:main}
	Let $M^n\subset\mathbb{S}^{n+1}$ be a closed, connected, embedded proper Dupin hypersurface, 
	and let $\mu_1>\cdots>\mu_g$ denote the ordered distinct principal curvatures with respect to a global unit normal field. Let
	$\mathcal{H}: \{(r_1,\ldots,r_g)\in\mathbb{R}^g:r_1>\cdots>r_g\}\rightarrow\mathbb{R}$ be a function that
	is strictly increasing in each variable. If
	\begin{equation}\label{eq:curvature-relation}
		\mathcal H(\mu_1,\ldots,\mu_g)\equiv c
	\end{equation}
	for some constant $c$, then $M$ is isoparametric.
\end{theorem}

Here ``strictly increasing in each variable'' means that
$\mathcal H(r_1,\cdots,r_g)<\mathcal H(s_1,\cdots,s_g)$ 
whenever $r_j\leq s_j$ for all $j$, with strict inequality for at least one $j$.
Since $M$ is proper Dupin, the multiplicities $m_j$ of the principal curvatures $\mu_j$ are positive constants.
For any integer $k\geq0$, the function
\[
\mathcal H(r_1,\ldots,r_g)=\sum_{j=1}^g m_j\,r_j^{2k+1}
\]
satisfies this property. Therefore, we obtain the following rigidity result.

\begin{corollary}\label{cor:odd-trace}
	Let $M^n\subset\mathbb{S}^{n+1}$ be a closed, connected, embedded proper Dupin hypersurface, 
	and let $A$ be the shape operator with respect to a global unit normal field. 
	If there exists an integer $k\geq0$ such that $\operatorname{tr}A^{2k+1}$ is constant, then $M$ is isoparametric.
\end{corollary}

A well-known conjecture of Yau \cite{Yau1982} states that the first eigenvalue of every closed, embedded minimal hypersurface $M^n\subset\mathbb{S}^{n+1}$ is $n$.
Tang and Yan \cite{TangYan} proved this conjecture for minimal isoparametric hypersurfaces (see also \cite{TangXieYan}), 
while Provenzano and Savo \cite[Theorem~1.8]{ProvenzanoSavo} showed that the first eigenvalue is strictly less than $n$
for nonminimal isoparametric hypersurfaces with $g>1$. 
Combining these results with Theorem~\ref{thm:main}, we deduce the following corollary, 
which in particular confirms Yau’s conjecture for closed embedded minimal proper Dupin hypersurfaces.

\begin{corollary}\label{cor:eigenvalue}
	Let $M$ satisfy the hypotheses of Theorem~\ref{thm:main}, 
	and let $\lambda_1(M)$ be the first positive eigenvalue of the Laplace--Beltrami operator on $M$. 
	Then the mean curvature $H=\frac{1}{n}\operatorname{tr}A$ is constant and
	\[
	\begin{cases}
		\lambda_1(M)=n(1+H^2), & g=1,\\
		\lambda_1(M)\leq n, & g>1,
	\end{cases}
	\]
	where equality in the second case holds if and only if $H=0$.
\end{corollary}

The rest of this paper is organized as follows.
In Section~\ref{sec2}, we construct a family of $1$-Lipschitz functions on $\mathbb{S}^{n+1}$
and establish a distance comparison inequality for corresponding focal intervals along normal geodesics. 
In Section~\ref{sec3}, using the first variation of length and the geometry of curvature leaves, 
we prove the existence of two distinct points whose oriented normal geodesics coincide up to a controlled translation of the parameter.
Finally, in Section~\ref{sec4}, we complete the proof of Theorem~\ref{thm:main}.

\section{Focal maps and global parameter functions}\label{sec2}
For $g=1$, the strict monotonicity of $\mathcal H$ implies that
$\mu_1$ is constant. We may therefore assume from now on that
$M^n\subset\mathbb S^{n+1}$ is a smooth, closed, connected,
embedded proper Dupin hypersurface with $g\geq2$.

\subsection{Preliminaries}
Let $f:M^n\hookrightarrow\mathbb S^{n+1}$ denote the inclusion map,
and let $A$ be the shape operator with respect to a global unit normal
field $\nu$ along $M$. Let $\mu_1>\cdots>\mu_g$ denote the ordered
distinct principal curvatures. The corresponding principal distributions
and multiplicities are given by
\[
T_j=\ker(A-\mu_j\mathrm{Id}),\quad m_j=\dim T_j.
\]
Since $M$ is proper Dupin, each $m_j$ is constant on $M$, and both
$\mu_j$ and $T_j$ are smooth.

For each $x\in M$, let $\gamma_x(s)$ be the unit-speed normal
geodesic with $\gamma_x(0)=f(x)$ and $\gamma_x'(0)=\nu(x)$.
The normal exponential map is given by
\begin{equation}\label{eq:normal}
	E:M\times\mathbb R\longrightarrow\mathbb S^{n+1},
	\quad E(x,s)=\gamma_x(s)=\cos s\,f(x)+\sin s\,\nu(x).
\end{equation}
For fixed $s\in\mathbb R$, the parallel map $f_s=E(\cdot,s)$
has the differential
$(df_s)_xX=(\cos s\,\id-\sin s\,A)X$
for $X\in T_xM$ (see \cite[p.~102]{CecilRyan2015}).
Consequently,
\begin{equation}\label{eq:dF}
	dE_{(x,s)}(X,b)
	=(\cos s\,\id-\sin s\,A)X+b\,\gamma_x'(s),
\end{equation}
where $X\in T_xM$ and $b\in\mathbb R$. Let $G$ denote the Gauss map of $M$ as a submanifold of
$\mathbb R^{n+2}$. Then we have
\[
G(x,\cos s\,f(x)+\sin s\,\nu(x))=E(x,s),
\]
and thus $E$ parametrizes the Gauss map $G$.

A point $\gamma_x(s)$ is called a
focal point of $M$ at $x$
if $\operatorname{rank}(df_s)_x<n$.
By the formula for $(df_s)_x$, this occurs precisely when
$\cos s-\mu_j(x)\sin s=0$ for some $j$.
The corresponding focal angles are determined by
\begin{equation}\label{eq:angles}
	\mu_j=\cot\theta_j,\quad
	0<\theta_1<\cdots<\theta_g<\pi.
\end{equation}
The focal map associated with $\mu_j$ is defined by
\begin{equation}\label{focalmap}
	f_{\theta_j}:M\longrightarrow\mathbb S^{n+1},
	\quad f_{\theta_j}(x)=\gamma_x(\theta_j(x)),
\end{equation}
and its image $f_{\theta_j}(M)$ is called the corresponding
focal set. Since $f_{\theta_j}(x)=E(x,\theta_j(x))$,
the identity in \eqref{eq:dF} and the chain rule yield
\begin{equation}\label{eq:focal-differential}
	(df_{\theta_j})_xX
	=(\cos\theta_j\,\id-\sin\theta_j\,A)X
	+(d\theta_j)_xX\,\gamma_x'(\theta_j),
\end{equation}
for $X\in T_xM$.

We now extend the indices to all integers by setting
\begin{equation}\label{extheta}
	\theta_{j+g}=\theta_j+\pi,\quad \mu_{j+g}=\mu_j,\quad
	T_{j+g}=T_j\quad \text{and}\quad m_{j+g}=m_j.
\end{equation}
It follows that
\begin{equation}\label{eq:sumgaps}
	\sum_{k=j}^{j+g-1}(\theta_{k+1}-\theta_k)=\pi.
\end{equation}
By the definition of $f_{\theta_j}$, we also have
\begin{equation}\label{cg}
f_{\theta_{j+g}}=-f_{\theta_j},\quad f_{\theta_{j+2g}}=f_{\theta_j}.
\end{equation}
Since
$d\mu_j=-\csc^2\theta_j\,d\theta_j$ and $d\mu_j|_{T_j}=0$, we obtain
\begin{equation}\label{eq:dupin-trace}
	d\theta_j|_{T_j}=0.
\end{equation}

A connected submanifold of $M$ is called a curvature surface if its tangent space at each point coincides with a principal space of the shape
operator. Let $S_j(x)$ denote the curvature leaf of $T_j$ through $x$,
that is, the maximal curvature surface of $T_j$ containing $x$.
Since $M$ is proper Dupin, the principal distribution $T_j$ is integrable
(see \cite{CecilRyan2015}). The following lemma summarizes some basic
properties of the focal maps.
\begin{lemma}\label{lem:focal-map}
	Suppose that $M$ is a proper Dupin hypersurface
	in $\mathbb{S}^{n+1}$ with a global unit normal field.
	For each $j\in\mathbb{Z}$, the focal map $f_{\theta_j}$ satisfies
	\begin{equation}\label{eq:focal-rank}
		\ker df_{\theta_j}=T_j,\quad
		\operatorname{rank}df_{\theta_j}=n-m_j.
	\end{equation}
	In particular, $f_{\theta_j}$ is constant along each curvature
	leaf of $T_j$. Moreover, every point $x\in M$ has an
	open neighbourhood $U$ such that $f_{\theta_j}(U)$ is a smooth
	embedded submanifold of $\mathbb S^{n+1}$ of dimension
	$n-m_j$.
\end{lemma}

\begin{proof}
	By \cite[Theorem~2.8 and Corollary~2.9]{CecilRyan2015},
	we have $T_j\subseteq\ker df_{\theta_j}$ and
	$\operatorname{rank}df_{\theta_j}=n-m_j$.
	Hence $\ker df_{\theta_j}=T_j$.
	The last assertion follows from the constant rank theorem.
\end{proof}

\subsection{Focal sets and their complements}
In this subsection, we study the focal sets and the
intrinsic distance on their complement. 
Let
\[
\mathcal F=\bigcup_{j=0}^{2g-1}f_{\theta_j}(M),
\qquad
\mathcal F^c=\mathbb S^{n+1}\setminus\mathcal F.
\]
Throughout the paper, we denote by $\rho$ the geodesic
distance on $\mathbb S^{n+1}$ and by $\ell(\eta)$ the length
of a piecewise smooth curve $\eta$.
	\begin{lemma}\label{lem:complement}
		Suppose that $M\subset \mathbb S^{n+1}$ is a closed, embedded proper Dupin
		hypersurface with $g$ distinct
		principal curvatures. Then $\mathcal F$ is closed
		and $\mathcal F^c$ is dense and path-connected.
		Moreover, for any $u,v\in\mathcal F^c$,
		\begin{equation}\label{eq:pathmetric}
			\rho(u,v)=\inf_{\eta\subset\mathcal F^c}\ell(\eta),
		\end{equation}
		where the infimum is taken over all piecewise smooth
		paths in $\mathcal F^c$ joining $u$ to $v$.
	\end{lemma}
\begin{proof}
		The compactness of $M$ and the continuity of
		$f_{\theta_j}$ imply that $\mathcal F$ is compact
		and hence closed in $\mathbb S^{n+1}$.
		By Lemma~\ref{lem:focal-map},
		$\operatorname{rank}df_{\theta_j}=n-m_j\leq n-1$.
		Thus Sard's theorem implies that each focal set
		$f_{\theta_j}(M)$ has measure zero in $\mathbb S^{n+1}$.
		Consequently, $\mathcal F$ has measure zero and
		$\mathcal F^c$ is dense.
				For any $u\in\mathcal F^c$ and
		$v\in\mathbb S^{n+1}\setminus\{\pm u\}$, set
		\[
		\xi_u(v)=
		\frac{v-\langle v,u\rangle u}
		{|v-\langle v,u\rangle u|}.
		\]
		Then $\xi_u(v)$ is the initial unit tangent vector
		of the unique minimizing geodesic from $u$ to $v$.
		Since $-\mathcal F=\mathcal F$ by \eqref{cg},
		we have $\pm u\notin\mathcal F$. Hence the maps
		\[
		\Phi_{u,j}:M\times(0,\pi)\longrightarrow\mathbb S^{n+1},
		\quad
		\Phi_{u,j}(x,t)=\cos t\,u+\sin t\,\xi_u(f_{\theta_j}(x))
		\]
		are well defined and smooth. For any $X\in T_j(x)$,
		the chain rule and Lemma~\ref{lem:focal-map} yield
		\[
		(d\Phi_{u,j})_{(x,t)}(X,0)
		=\sin t\,(d\xi_u)_{f_{\theta_j}(x)}
		(df_{\theta_j})_xX=0.
		\]
		Thus $T_j(x)\times\{0\}\subseteq\ker(d\Phi_{u,j})_{(x,t)}$,
		and hence
		$\operatorname{rank}(d\Phi_{u,j})_{(x,t)}
		\leq n+1-m_j\leq n$.
		By Sard's theorem, the set
\[
B_u=\bigcup_{j=0}^{2g-1}
\Phi_{u,j}(M\times(0,\pi))
\]
		has measure zero.
		
		We claim that for any
		$w\notin B_u\cup\{\pm u\}$,
		the unit-speed minimizing geodesic $\eta$ from $u$ to $w$
		is contained in $\mathcal F^c$.
	Indeed, since $\xi_u(w)$ is the initial unit
	tangent vector of $\eta$ at $u$, we have
		\[
		\eta(t)=\cos t\,u+\sin t\,\xi_u(w),
		\quad 0\leq t\leq\rho(u,w)<\pi.
		\]
Suppose that $\eta(t_0)=f_{\theta_j}(x)$
		for some $t_0\in(0,\rho(u,w)]$.
		Since the restriction of $\eta$ to $[0,t_0]$ is the
		unique unit-speed minimizing geodesic from $u$ to
		$f_{\theta_j}(x)$, we have
		$\xi_u(f_{\theta_j}(x))=\eta'(0)=\xi_u(w)$.
		It follows that
\[
w=\eta(\rho(u,w))
=\Phi_{u,j}(x,\rho(u,w))\in B_u,
\]
		which is a contradiction.
		
		Finally, for distinct $u,v\in\mathcal F^c$,
		let $w$ be the midpoint of a minimizing geodesic
		from $u$ to $v$. Since
		$B_u\cup B_v\cup\{\pm u,\pm v\}$
		has measure zero, we can choose a sequence
		$\{w_k\}$ in its complement converging to $w$.
		By the preceding claim, joining the minimizing
		geodesics from $u$ to $w_k$ and from $w_k$ to $v$
		yields a piecewise smooth path $\eta_k$ in
		$\mathcal F^c$ satisfying
		\[
		\ell(\eta_k)=\rho(u,w_k)+\rho(w_k,v)
		\longrightarrow\rho(u,v).
		\]
		This proves that $\mathcal F^c$ is path-connected.
		Since the length of any piecewise smooth path
		joining $u$ to $v$ is at least $\rho(u,v)$,
		the desired distance identity \eqref{eq:pathmetric} follows.
\end{proof}

\subsection{Global parameter functions}
 In this subsection, we construct global $1$-Lipschitz
functions on $\mathbb{S}^{n+1}$ associated with the
intervals between consecutive focal angles. 

For $y\in\mathbb S^{n+1}$, consider the height function
$h_y(x)=\langle f(x),y\rangle$ on $M$.
Recall that a compact, connected submanifold
$M\subset\mathbb S^{n+1}\subset\mathbb R^{n+2}$
is tight with respect to $\mathbb Z_2$ if every
Morse height function $h_y$ has exactly
$\beta(M,\mathbb Z_2)$ critical points, where
$\beta(M,\mathbb Z_2)$ denotes the sum of the
$\mathbb Z_2$-Betti numbers of $M$.
For submanifolds of a sphere, tautness and tightness
are equivalent (see \cite[p.~138]{CecilRyan2015}).
By Thorbergsson's theorem \cite{Thorbergsson}
(see also \cite[Section~1 and p.~205]{TerngThorbergsson}),
a compact, connected, embedded proper Dupin hypersurface
$M\subset\mathbb S^{n+1}$ with $g$ distinct principal
curvatures is taut and satisfies $\beta(M,\mathbb Z_2)=2g$.
Consequently, whenever $h_y$ is a Morse function,
we have
\begin{equation}\label{eq:critical-number}
	\#\operatorname{Crit}(h_y)
	=\beta(M,\mathbb Z_2)=2g.
\end{equation}

For each $j\in\mathbb Z$, consider the open subset
\[
D_j=\{(x,s)\in M\times\mathbb R:
\theta_j(x)<s<\theta_{j+1}(x)\}.
\]
Although the normal exponential map $E$ is not injective,
we show below that each $y\in\mathcal F^c$ has a unique
preimage $(x,s)\in D_j$ under $E$. This allows us to
define a parameter function $F_j(y)=s$ on $\mathcal F^c$
and extend it to a global $1$-Lipschitz function on
$\mathbb S^{n+1}$.
\begin{lemma}\label{lem:branches}
	Let $M\subset \mathbb{S}^{n+1}$ be a closed, connected, embedded proper Dupin
hypersurface with $g\geq 2$
distinct principal curvatures.
	For each $j\in\mathbb{Z}$, there exists a function
\(F_j:\mathbb{S}^{n+1}\rightarrow\mathbb{R}\)
	such that for any $u,v\in\mathbb{S}^{n+1}$,
\begin{equation}\label{lip}
|F_j(u)-F_j(v)|\leq\rho(u,v).
\end{equation}
Moreover, for every $x\in M$ and
$s\in[\theta_j(x),\theta_{j+1}(x)]$, we have
		\begin{equation}\label{eq:branch}
		F_j(\gamma_x(s))=s.
	\end{equation}
\end{lemma}
\begin{proof}
We first show that for every $y\in\mathcal F^c$,
there exists a unique pair $(x,s)\in D_j$ such that
$E(x,s)=y$. By \cite[Theorem~2.1]{CecilRyan2015},
the differential of $E$ is nonsingular at every
$(x,s)\in D_j$. The inverse function theorem implies that
\[
E|_{D_j}:D_j\longrightarrow\mathbb S^{n+1}
\]
is a local diffeomorphism. Since every local
diffeomorphism is an open map, $E(D_j)$ is open
in $\mathbb S^{n+1}$. By the density of $\mathcal F^c$
established in Lemma~\ref{lem:complement},
$E(D_j)\cap\mathcal F^c$ is a nonempty open subset
of $\mathcal F^c$.

On the other hand, the compactness of $M$ and the
continuity of the focal angles imply that
$\overline{D_j}$ is compact, and hence
$E(\overline{D_j})$ is closed in $\mathbb S^{n+1}$.
Since $E(\partial D_j)\subseteq\mathcal F$, we have
\[
E(D_j)\cap\mathcal F^c
=E(\overline{D_j})\cap\mathcal F^c.
\]
Thus $E(D_j)\cap\mathcal F^c$ is also closed in
$\mathcal F^c$. By the connectedness of $\mathcal F^c$
established in Lemma~\ref{lem:complement}, we obtain
$E(D_j)\cap\mathcal F^c=\mathcal F^c$, or equivalently,
\begin{equation}\label{exist}
	\mathcal F^c\subseteq E(D_j).
\end{equation}
This proves the existence.

We now prove the uniqueness. Fix $y\in\mathcal F^c$.
Since $y\notin\mathcal F$, it is a regular value of
the Gauss map $G$,
which is parametrized by $E$.
By \cite[Theorem~2.32]{CecilRyan2015}, $h_y$ is a
Morse function. It then follows from
\eqref{eq:critical-number} that
\begin{equation}\label{cri}
	\#\operatorname{Crit}(h_y)=2g.
\end{equation}
A point $x\in M$ is a critical point of $h_y$ if and
only if
\begin{equation}\label{cri1}
	\langle df_x(X),y\rangle=0
	\quad\text{for all }X\in T_xM.
\end{equation}
Since the orthogonal complement of $df_x(T_xM)$ in
$\mathbb R^{n+2}$ is spanned by $f(x)$ and $\nu(x)$,
\eqref{cri1} is equivalent to
\[
y=\cos s\,f(x)+\sin s\,\nu(x)=E(x,s)
\]
for some $s$ uniquely determined modulo $2\pi$.
By \eqref{extheta}, $\theta_{j+2g}(x)=\theta_j(x)+2\pi$,
and then $s$ can be uniquely chosen in
$[\theta_j(x),\theta_{j+2g}(x))$.
Since $y\notin\mathcal F$, the parameter $s$ cannot
equal any focal angle $\theta_k(x)$. Thus there exists
a unique index $k\in\{j,\ldots,j+2g-1\}$ such that
$\theta_k(x)<s<\theta_{k+1}(x)$.

Consequently, there is a one-to-one correspondence
between the critical points of $h_y$ and the preimages
of $y$ under $E$ in $\bigcup_{k=j}^{j+2g-1}D_k$.
By \eqref{cri}, we obtain
\begin{equation}\label{cri2}
	\#\left(E^{-1}(y)\cap
	\bigcup_{k=j}^{j+2g-1}D_k\right)
	=\#\operatorname{Crit}(h_y)=2g.
\end{equation}
On the other hand, by \eqref{exist}, each of the $2g$
pairwise disjoint sets $D_j,\ldots,D_{j+2g-1}$
contains at least one preimage of $y$.
It follows from \eqref{cri2} that each of these sets
contains exactly one preimage of $y$.

Combining existence and uniqueness, we define
\[
F_j:\mathcal F^c\longrightarrow\mathbb R,
\quad F_j(y)=s,
\]
where $(x,s)\in D_j$ is the unique pair satisfying
$E(x,s)=y$. Since the restriction
\[
E:D_j\cap E^{-1}(\mathcal F^c)
\longrightarrow\mathcal F^c
\]
is a bijective local diffeomorphism, it is a
diffeomorphism. Hence, $F_j$ is smooth on
$\mathcal F^c$.
	
Next, we establish the $1$-Lipschitz property of $F_j$
and extend it to the entire sphere.
Let $(x,s)\in D_j\cap E^{-1}(\mathcal F^c)$,
$y=E(x,s)$ and $Y\in T_y\mathbb S^{n+1}$.
Since $E|_{D_j}$ is a local diffeomorphism,
$dE_{(x,s)}$ is an isomorphism. Thus there exists
$(X,b)\in T_xM\times\mathbb R$ such that
$Y=dE_{(x,s)}(X,b)$.
By \eqref{eq:dF}, the orthogonality of its two terms on the right-hand side
and the fact that $|\gamma_x'(s)|=1$ imply that
$\langle\gamma_x'(s),Y\rangle=b$.
On the other hand, differentiating the identity
$F_j(E(x,s))=s$ in the direction $(X,b)$
and applying the chain rule, we obtain
\begin{equation}\label{Lip1}
	(dF_j)_y(Y)
	=d(F_j\circ E)_{(x,s)}(X,b)
	=b=\langle\gamma_x'(s),Y\rangle.
\end{equation}
Since $(dF_j)_y(Y)=\langle\nabla F_j(y),Y\rangle$
for every $Y\in T_y\mathbb S^{n+1}$, where $\nabla F_j$
denotes the gradient of $F_j$, it follows that
\begin{equation}\label{Lip2}
	\nabla F_j(y)=\gamma_x'(s),
	\quad |\nabla F_j(y)|=1.
\end{equation}
	
	According to Lemma~\ref{lem:complement}, for any $u,v\in \mathcal F^c$,
	there exists a piecewise smooth path
	$\eta:[t_0,t_1]\to \mathcal F^c$ joining $u$ to $v$. By the identities in \eqref{Lip1}, \eqref{Lip2} and the Cauchy--Schwarz inequality, we obtain
	\[
	\begin{aligned}
		|F_j(u)-F_j(v)|
		&\leq\int_{t_0}^{t_1}
		\left|dF_j(\eta'(t))\right|\,dt
		\leq\int_{t_0}^{t_1}
		|\nabla F_j(\eta(t))|\,
		|\eta'(t)|\,dt
		=\ell(\eta).
	\end{aligned}
	\]
	Taking the infimum over all such paths $\eta$ and using \eqref{eq:pathmetric},
	we have
\begin{equation}\label{lipp}
	|F_j(u)-F_j(v)|
\leq \rho(u,v).
\end{equation}
Since $\mathcal F^c$ is dense in $\mathbb S^{n+1}$,
the estimate \eqref{lipp} implies that $F_j$ admits a unique
$1$-Lipschitz extension to the entire sphere. We still denote this extension by $F_j$.
	
Finally, we show \eqref{eq:branch}. 
For $(x,s)\in D_j$, since $E|_{D_j}$ is a local
diffeomorphism, there exists an open neighbourhood
$U\subset D_j$ of $(x,s)$ such that $E|_U$ is a
diffeomorphism onto an open neighbourhood of $E(x,s)$.
By the density of $\mathcal F^c$, we can choose a sequence
$\{y_k\}\subset E(U)\cap \mathcal F^c$ converging to $E(x,s)$.
Set $(x_k,s_k)=(E|_U)^{-1}(y_k)$.
The continuity of $(E|_U)^{-1}$ implies that
$(x_k,s_k)\to(x,s)$. By the definition of $F_j$,
we have $F_j(y_k)=s_k$. Therefore, the
continuity of $F_j$ yields
\begin{equation}\label{eq1}
	F_j(E(x,s))
	=\lim_{k\to\infty}F_j(y_k)
	=\lim_{k\to\infty}s_k=s.
\end{equation}
Thus $F_j(E(x,s))=s$ for every $(x,s)\in D_j$.
For each fixed $x\in M$, letting $s$ tend to either
$\theta_j(x)$ or $\theta_{j+1}(x)$ and using continuity
again, we obtain
\[
F_j(\gamma_x(s))=s,\quad
\theta_j(x)\leq s\leq\theta_{j+1}(x).
\]
This completes the proof.
\end{proof}

For the arguments in Sections \ref{sec3} and \ref{sec4}, we record a direct consequence of
Lemma~\ref{lem:branches}. For any $x_1, x_2\in M$ and
\[
s_1\in[\theta_j(x_1),\theta_{j+1}(x_1)],
\quad
s_2\in[\theta_j(x_2),\theta_{j+1}(x_2)],
\]
it follows from \eqref{lip} and \eqref{eq:branch} that
\begin{equation}\label{eq:interval-distance}
	\begin{aligned}
		|s_1-s_2|
		&=|F_j(\gamma_{x_1}(s_1))-F_j(\gamma_{x_2}(s_2))|
		\leq\rho(\gamma_{x_1}(s_1),\gamma_{x_2}(s_2)).
	\end{aligned}
\end{equation}

\section{Existence of two points with coinciding normal geodesics}\label{sec3}
\subsection{Auxiliary lemmas} In this subsection, 
we establish some auxiliary lemmas for the
construction in the next subsection.

For a compact isoparametric hypersurface, consecutive
focal points along each normal geodesic lie alternately
on its two disjoint focal submanifolds
(see \cite[Theorem~3.45]{CecilRyan2015}).
For compact embedded proper Dupin hypersurfaces,
Thorbergsson's theorem
(see \cite[Theorem~3.62]{CecilRyan2015})
ensures that the first focal submanifolds on either
side of $M$ are disjoint.
The following lemma extends this disjointness property
to any two consecutive focal sets.
\begin{lemma}\label{lem:disjoint-focal-sets}
	Let $M$ be a smooth, closed, connected, embedded
	proper Dupin hypersurface in $\mathbb S^{n+1}$.
	Then
	$f_{\theta_j}(M)\cap f_{\theta_{j+1}}(M)=\varnothing$
	for every $j\in\mathbb Z$.
\end{lemma}

\begin{proof}
	Suppose that there exist $x_1,x_2\in M$ and
	$j\in\mathbb Z$ such that
	\begin{equation}\label{lemma321}
		y:=f_{\theta_j}(x_1)=f_{\theta_{j+1}}(x_2).
	\end{equation}
	Set $s_0=F_j(y)$, where $F_j$ is the global
	$1$-Lipschitz function constructed in
	Lemma~\ref{lem:branches}. By \eqref{eq:branch},
	we have $F_j(\gamma_{x_i}(s))=s$ for
	$s\in[\theta_j(x_i),\theta_{j+1}(x_i)]$, $i=1,2$.
	Consequently,
	\[
	\theta_{j+1}(x_2)=s_0=\theta_j(x_1),
	\quad
	\gamma_{x_1}(s_0)=\gamma_{x_2}(s_0)=y.
	\]
	
	Consider the piecewise smooth curve $\gamma$ obtained
	by joining the two unit-speed geodesic segments
	$\gamma_{x_2}|_{[\theta_j(x_2),s_0]}$ and
	$\gamma_{x_1}|_{[s_0,\theta_{j+1}(x_1)]}$ at $y$.
	Since both segments are unit-speed, we have
	$\ell(\gamma)=\theta_{j+1}(x_1)-\theta_j(x_2)$.
	By \eqref{eq:branch} and the $1$-Lipschitz property
	of $F_j$, we obtain
	\[
	\begin{aligned}
		\ell(\gamma)
		&=F_j(f_{\theta_{j+1}}(x_1))
		-F_j(f_{\theta_j}(x_2))\\
		&\leq\rho(f_{\theta_j}(x_2),
		f_{\theta_{j+1}}(x_1))\\
		&\leq\ell(\gamma).
	\end{aligned}
	\]
	Thus $\gamma$ realizes the distance between its
	endpoints and is therefore a length-minimizing
	curve. Since $\gamma$ is parametrized by arc length,
	it is a geodesic.
	In particular,
	\[
	\gamma_{x_1}'(s_0)=\gamma_{x_2}'(s_0).
	\]
	
	On the other hand, by the definition of
	$\gamma_{x_i}$, we have
	\[
	f(x_i)=\cos s_0\,\gamma_{x_i}(s_0)
	-\sin s_0\,\gamma_{x_i}'(s_0),
	\quad i=1,2.
	\]
	Consequently, $f(x_1)=f(x_2)$.
	The injectivity of $f$ yields $x_1=x_2$,
	and hence
	\[
	\theta_j(x_1)=\theta_{j+1}(x_2)
	=\theta_{j+1}(x_1),
	\]
	which contradicts the strict inequality
	$\theta_j(x_1)<\theta_{j+1}(x_1)$.
	This completes the proof.
\end{proof}

 An $m$-dimensional metric sphere in
$\mathbb S^{n+1}$ is the intersection of $\mathbb S^{n+1}$
with an $(m+1)$-dimensional affine subspace, provided
that the intersection has dimension $m$.
The affine hull of a nonempty subset $S$ of a Euclidean
space, denoted by $\operatorname{aff}(S)$, is the smallest
affine subspace containing $S$.
In particular, if an $m$-dimensional round sphere $S^m$
is contained in the unit sphere, then
$\dim\operatorname{aff}(S^m)=m+1$ and
\begin{equation}\label{hull}
	S^m=\{w\in\operatorname{aff}(S^m):|w|=1\}.
\end{equation}

For a compact embedded isoparametric hypersurface,
the image $f(S_j(x))$ of each curvature leaf $S_j(x)$
is an $m_j$-dimensional metric sphere with Euclidean
radius $|\sin\theta_j|$ and Euclidean center
$\cos\theta_j\,f_{\theta_j}(x)$
(see \cite[Section~4]{Chi2021}). Moreover, the unit normal vectors to the corresponding
focal submanifold at $f_{\theta_j}(x)$ are precisely
the tangent vectors to the normal geodesics at that
point arising from $S_j(x)$
(see \cite[pp.~105 and 133]{CecilRyan2015}).
The following lemma extends this characterization
to compact embedded proper Dupin hypersurfaces.

\begin{lemma}\label{lem:leaf-directions}
	Let $M\subset\mathbb S^{n+1}$ be a smooth, closed, connected, embedded
	proper Dupin hypersurface.
	Then for any $j\in\mathbb Z$ and $x\in M$, the
	following assertions hold:
	\begin{enumerate}
		\item The curvature leaf $S_j(x)$ is compact,
		and $f(S_j(x))$ is an $m_j$-dimensional metric
		sphere. Moreover, for every $p\in S_j(x)$,
		$f_{\theta_j}(p)=f_{\theta_j}(x)$ and
		$\theta_j(p)=\theta_j(x)$.
		
		\item For any unit vector
		$Y\in T_{f_{\theta_j}(x)}\mathbb S^{n+1}$,
		there exists a point $p\in S_j(x)$ such that
		$Y=\gamma'_p(\theta_j(x))$ if and only if
		\begin{equation}\label{eq:direction-test}
			\langle Y,(df_{\theta_j})_xX\rangle
			=(d\theta_j)_xX
			\quad\text{for all }X\in T_xM.
		\end{equation}
	\end{enumerate}
\end{lemma}
\begin{proof}
	Since $M$ is a compact embedded proper Dupin
	hypersurface, it follows from
	\cite[p.~67]{CecilRyan2015} that $S_j(x)$ is compact
	and $f(S_j(x))$ is an $m_j$-dimensional metric sphere
	in $\mathbb S^{n+1}$. On the other hand, by
	Lemma~\ref{lem:focal-map} and the Dupin condition,
	both $f_{\theta_j}$ and $\theta_j$ are constant
	along $S_j(x)$. This proves (1).
	
	We now prove the necessity of \eqref{eq:direction-test}.  We denote by $M/T_j$ the leaf space of the foliation
	determined by $T_j$, and by $\pi_j:M\to M/T_j$
	the natural projection given by $\pi_j(p)=S_j(p)$.
	According to \cite[Theorems~2.12 and 2.17]{CecilRyan2015},
	$M/T_j$ is a smooth $(n-m_j)$-dimensional manifold,
	$\pi_j$ is a smooth submersion, and the focal map
	$f_{\theta_j}$ factors through an immersion
	$\bar f_{\theta_j}:M/T_j\to\mathbb S^{n+1}$ as
	\begin{equation}\label{map1}
		f_{\theta_j}=\bar f_{\theta_j}\circ\pi_j.
	\end{equation}
	Since $\pi_j$ is a smooth submersion and $\theta_j$
	is constant along each fibre of $\pi_j$, there exists
	a smooth function $\bar\theta_j:M/T_j\to\mathbb R$
	such that
	\begin{equation}\label{map2}
		\theta_j=\bar\theta_j\circ\pi_j.
	\end{equation}
		For any $p\in S_j(x)$, we have $\pi_j(p)=\pi_j(x)$.
		Since $\pi_j$ is a smooth submersion, the differential
		$(d\pi_j)_p:T_pM\to T_{\pi_j(p)}(M/T_j)$ is surjective.
		Thus, for any $X\in T_xM$, there exists
		$\widetilde X\in T_pM$ such that
		$(d\pi_j)_p\widetilde X=(d\pi_j)_xX$.
		Applying the chain rule to \eqref{map1} and \eqref{map2},
		we obtain
		\begin{equation}\label{map}
			(df_{\theta_j})_p\widetilde X=(df_{\theta_j})_xX,
			\quad
			(d\theta_j)_p\widetilde X=(d\theta_j)_xX.
		\end{equation}
		Since $\theta_j(p)=\theta_j(x)$, taking the inner product of both sides of \eqref{eq:focal-differential} 
		at $p$ with 
		$\gamma'_p(\theta_j(x))$ and using the orthogonality
		of its two terms, we obtain
		$\langle\gamma'_p(\theta_j(x)),(df_{\theta_j})_p\widetilde X\rangle
		=(d\theta_j)_p\widetilde X$.
		Combining this with \eqref{map} yields
		\begin{equation}\label{part1}
			\langle\gamma'_p(\theta_j(x)),(df_{\theta_j})_xX\rangle
			=(d\theta_j)_xX.
		\end{equation}
		This proves the necessity of \eqref{eq:direction-test}.
	
We now prove its sufficiency. Let
$Y\in T_{f_{\theta_j}(x)}\mathbb S^{n+1}$ be a unit
vector satisfying \eqref{eq:direction-test}.
Taking $p=x$ in \eqref{part1}, we see that
$\gamma'_x(\theta_j(x))$ also satisfies
\eqref{eq:direction-test}. Subtracting the two
identities, we obtain
\[
\langle Y-\gamma'_x(\theta_j(x)),(df_{\theta_j})_xX\rangle=0
\quad\text{for all }X\in T_xM.
\]
	Consequently, the set of vectors in
	$T_{f_{\theta_j}(x)}\mathbb S^{n+1}$ satisfying
	\eqref{eq:direction-test} is the affine subspace
	\[
	\mathcal{A}=\gamma'_x(\theta_j(x))
	+\bigl((df_{\theta_j})_x(T_xM)\bigr)^\perp,
	\]
	where the orthogonal complement is taken in
	$T_{f_{\theta_j}(x)}\mathbb S^{n+1}$.
By Lemma~\ref{lem:focal-map}, we have
$\dim\mathcal A=(n+1)-(n-m_j)=m_j+1$.
For every $p\in S_j(x)$, it follows from (1),
\eqref{eq:normal} and \eqref{focalmap} that
\begin{equation}\label{G1}
	\begin{aligned}
		\gamma'_p(\theta_j(x))
		&=-\sin\theta_j(x)\,f(p)
		+\cos\theta_j(x)\,\nu(p)\\
		&=\frac{\cos\theta_j(x)\,f_{\theta_j}(x)-f(p)}
		{\sin\theta_j(x)}.
	\end{aligned}
\end{equation}
	Here the last equality follows by eliminating $\nu(p)$
	using the identity
	$f_{\theta_j}(x)=\cos\theta_j(x)\,f(p)
	+\sin\theta_j(x)\,\nu(p)$. By $(1)$, $f(S_j(x))$ is an $m_j$-dimensional metric
	sphere. Thus \eqref{G1} implies that
	\[
	\Sigma=\{\gamma'_p(\theta_j(x)):p\in S_j(x)\}
	\]
	is a round $m_j$-dimensional sphere in
	$T_{f_{\theta_j}(x)}\mathbb S^{n+1}$.
	By \eqref{part1}, $\Sigma\subseteq\mathcal A$,
	and hence $\operatorname{aff}(\Sigma)\subseteq\mathcal A$.
	Since both affine spaces have dimension $m_j+1$,
	we have $\operatorname{aff}(\Sigma)=\mathcal A$.
	Moreover, since every vector in $\Sigma$ has unit length,
	it follows from \eqref{hull} that
	\[
	\Sigma=\{Y\in\mathcal A:|Y|=1\}.
	\]
	Therefore, every unit vector $Y$ satisfying
	\eqref{eq:direction-test} can be written as
	$Y=\gamma'_p(\theta_j(x))$ for some $p\in S_j(x)$.
	This completes the proof.
\end{proof}

\subsection{Coincidence of normal geodesics}

Let $\delta$ be the smallest gap between consecutive
focal angles, namely,
\[
\delta=\min_{\substack{x\in M\\1\leq j\leq g}}
(\theta_{j+1}(x)-\theta_j(x)).
\]
By compactness, there exist $x_0\in M$ and
$i\in\{1,\ldots,g\}$ such that
\begin{equation}\label{eq:d}
	\theta_{i+1}(x_0)-\theta_i(x_0)=\delta.
\end{equation}
The strict ordering of the focal angles and
\eqref{eq:sumgaps} imply that $0<\delta\leq\pi/g$.
With the aid of the preceding two lemmas, we now
establish the key geometric result for the proof
of Theorem~\ref{thm:main}.
\begin{lemma}\label{prop:pair}
	Let $M\subset\mathbb S^{n+1}$  be a smooth, closed, connected, embedded
	proper Dupin hypersurface with
	$g\geq 2$ distinct principal curvatures.
	Then there exist two distinct points $p,q\in M$
	and a constant $s_0\in(0,2\delta]$ such that
	\begin{equation}\label{eq:pair}
		\gamma_p(t)=\gamma_q(t+s_0)
		\quad\text{for all }t\in\mathbb R.
	\end{equation}
\end{lemma}
\begin{proof} 
We fix the index $i$ in \eqref{eq:d} throughout the construction.
Define
\begin{equation}\label{eq:Ddef}
	s_0=\min_{p,q\in M}
	\left\{
	\rho\left(f_{\theta_{i+1}}(q),f_{\theta_i}(p)\right)
	+\theta_{i+1}(q)-\theta_i(p)
	\right\}.
\end{equation}
By continuity and the compactness of $M\times M$,
there exist $x_1,x_2\in M$ such that
\(
s_0=\rho\left(f_{\theta_i}(x_1),f_{\theta_{i+1}}(x_2)\right)
+\theta_{i+1}(x_2)-\theta_i(x_1).
\)
It follows from \eqref{eq:interval-distance} that
\[
\begin{aligned}
	|\theta_{i+1}(x_2)-\theta_i(x_1)|
	&\leq
	\rho\left(f_{\theta_i}(x_1),f_{\theta_{i+1}}(x_2)\right),
\end{aligned}
\]
and hence $s_0\geq0$.
On the other hand, by the choice of $x_0$ in
\eqref{eq:d}, we have
\begin{equation}\label{S01}
\begin{aligned}
	s_0
	&\leq \rho\left(f_{\theta_i}(x_0),f_{\theta_{i+1}}(x_0)\right)
	+\delta\leq 2\delta,
\end{aligned}
\end{equation}
where the last inequality follows from the fact that
the unit-speed geodesic $\gamma_{x_0}$ joins the two
focal points over an interval of length $\delta$. Thus
\begin{equation}\label{eq:D-bound}
	0\leq s_0\leq 2\delta.
\end{equation}

According to Lemma~\ref{lem:disjoint-focal-sets},
$f_{\theta_i}(x_1)\neq f_{\theta_{i+1}}(x_2)$.
Let
\(
\eta:
[0,\rho\left(f_{\theta_i}(x_1),f_{\theta_{i+1}}(x_2)\right)]
\rightarrow \mathbb S^{n+1}
\)
be a unit-speed shortest geodesic from
$f_{\theta_{i+1}}(x_2)$ to $f_{\theta_i}(x_1)$.
Then
\(
\ell(\eta)=
\rho\left(f_{\theta_i}(x_1),f_{\theta_{i+1}}(x_2)\right)>0.
\)
By the definition of $s_0$,
\(s_0=\ell(\eta)+\theta_{i+1}(x_2)-\theta_i(x_1)\).
Choose arbitrary vectors $X_1\in T_{x_1}M$ and
$X_2\in T_{x_2}M$, and take smooth curves
$x_{1,\varepsilon}$ and $x_{2,\varepsilon}$ in $M$
such that
\[
x_{k,0}=x_k,\quad x'_{k,0}=X_k, \quad \text{for } k=1,2.
\]
We construct a smooth variation \(
\eta_\varepsilon:[0,\ell(\eta)]
\rightarrow\mathbb S^{n+1}
\) of $\eta$ satisfying
\begin{equation}\label{vari1}
	\begin{cases}
	\eta_0=\eta,\quad
	\eta_\varepsilon(0)=f_{\theta_{i+1}}(x_{2,\varepsilon}),\\
	\eta_\varepsilon(\ell(\eta))
	=f_{\theta_i}(x_{1,\varepsilon}).
	\end{cases}
\end{equation}
Indeed, set
\[
\begin{aligned}
	J_\varepsilon(s)
	={}&\eta(s)
	+\left(1-\frac{s}{\ell(\eta)}\right)
	\bigl(f_{\theta_{i+1}}(x_{2,\varepsilon})
	-f_{\theta_{i+1}}(x_2)\bigr)
	+\frac{s}{\ell(\eta)}
	\bigl(f_{\theta_i}(x_{1,\varepsilon})
	-f_{\theta_i}(x_1)\bigr).
\end{aligned}
\]
Since $J_0(s)=\eta(s)$ has unit length, compactness
of $[0,\ell(\eta)]$ and continuity imply that
$J_\varepsilon(s)\neq0$ for sufficiently small
$|\varepsilon|$. Thus
\[
\eta_\varepsilon(s)
=\frac{J_\varepsilon(s)}{|J_\varepsilon(s)|}
\]
defines a smooth variation satisfying
\eqref{vari1}.
 Since $\eta_0=\eta$ is unit-speed, the smoothness of
the variation and the compactness of $[0,\ell(\eta)]$
ensure that $\eta_\varepsilon$ is regular for sufficiently
small $|\varepsilon|$. Thus
$\ell(\eta_\varepsilon)$ is differentiable with respect
to $\varepsilon$ near $0$.

Let $Y(s)=\left.\frac{\partial\eta_\varepsilon(s)}
{\partial\varepsilon}\right|_{\varepsilon=0}$
be the variational vector field along $\eta$.
Differentiating the two endpoint identities in
\eqref{vari1} with respect to $\varepsilon$
at $\varepsilon=0$, we obtain
\[
Y(0)=(df_{\theta_{i+1}})_{x_2}X_2,
\quad
Y(\ell(\eta))=(df_{\theta_i})_{x_1}X_1.
\]
By the definition of $s_0$, we have
\[
\begin{aligned}
	&\ell(\eta_\varepsilon)
	+\theta_{i+1}(x_{2,\varepsilon})
	-\theta_i(x_{1,\varepsilon})\\
	&\quad\geq
	\rho(f_{\theta_{i+1}}(x_{2,\varepsilon}),
	f_{\theta_i}(x_{1,\varepsilon}))
	+\theta_{i+1}(x_{2,\varepsilon})
	-\theta_i(x_{1,\varepsilon})
	\geq s_0.
\end{aligned}
\]
Since equality holds at $\varepsilon=0$, we obtain
\begin{equation}\label{var}
	\left.\frac{d}{d\varepsilon}\right|_{\varepsilon=0}
	\bigl(\ell(\eta_\varepsilon)
	+\theta_{i+1}(x_{2,\varepsilon})
	-\theta_i(x_{1,\varepsilon})\bigr)=0.
\end{equation}
Since $\eta$ is a unit-speed geodesic, the first
variation formula for length
yields
\[
\begin{aligned}
	\left.\frac{d}{d\varepsilon}\right|_{\varepsilon=0}
	\ell(\eta_\varepsilon)
	&=\langle Y(\ell(\eta)),\eta'(\ell(\eta))\rangle
	-\langle Y(0),\eta'(0)\rangle\\
	&=\langle\eta'(\ell(\eta)),(df_{\theta_i})_{x_1}X_1\rangle-\langle\eta'(0),(df_{\theta_{i+1}})_{x_2}X_2\rangle.
\end{aligned}
\]
Substituting this into \eqref{var}, we obtain
\begin{equation}\label{vari5}
	\begin{aligned}
	&\langle\eta'(\ell(\eta)),(df_{\theta_i})_{x_1}X_1\rangle
	-(d\theta_i)_{x_1}X_1=
	\langle\eta'(0),(df_{\theta_{i+1}})_{x_2}X_2\rangle
	-(d\theta_{i+1})_{x_2}X_2.
\end{aligned}
\end{equation}
Taking $X_2=0$ and $X_1=0$ in \eqref{vari5},
respectively, we obtain
\begin{align}
	\langle\eta'(\ell(\eta)),(df_{\theta_i})_{x_1}X_1\rangle
	&=(d\theta_i)_{x_1}X_1,\label{eq:first-var-P}\\
	\langle\eta'(0),(df_{\theta_{i+1}})_{x_2}X_2\rangle
	&=(d\theta_{i+1})_{x_2}X_2.\label{eq:first-var-Q}
\end{align}

Since $\eta$ is a unit-speed geodesic,
$\eta'(\ell(\eta))$ and $\eta'(0)$ are unit vectors in
$T_{f_{\theta_i}(x_1)}\mathbb S^{n+1}$ and
$T_{f_{\theta_{i+1}}(x_2)}\mathbb S^{n+1}$,
respectively.
Applying Lemma~\ref{lem:leaf-directions} to the two
identities in \eqref{eq:first-var-P} and \eqref{eq:first-var-Q}, we obtain
a point $p\in S_i(x_1)$ and a point
$q\in S_{i+1}(x_2)$ such that
\begin{equation}\label{eq:normal-PQ}
	\begin{alignedat}{2}
		f_{\theta_i}(p)&=f_{\theta_i}(x_1),\qquad
		&f_{\theta_{i+1}}(q)&=f_{\theta_{i+1}}(x_2),\\
		\theta_i(p)&=\theta_i(x_1),
		&\theta_{i+1}(q)&=\theta_{i+1}(x_2),\\
		\eta'(\ell(\eta))&=\gamma'_p(\theta_i(x_1)),
		&\eta'(0)&=\gamma'_q(\theta_{i+1}(x_2)).
	\end{alignedat}
\end{equation}
By \eqref{eq:normal-PQ} and the definition of $\eta$, we have
\[
\begin{aligned}
	\gamma_p(\theta_i(x_1))&=\eta(\ell(\eta)),&
	\gamma'_p(\theta_i(x_1))&=\eta'(\ell(\eta)),\\
	\gamma_q(\theta_{i+1}(x_2))&=\eta(0),&
	\gamma'_q(\theta_{i+1}(x_2))&=\eta'(0).
\end{aligned}
\]
Hence,
the uniqueness of solutions to the geodesic initial value problem yields, for \( s\in[0,\ell(\eta)]\),
\begin{equation}\label{eq:one-circle}
	\gamma_p(s+\theta_i(x_1)-\ell(\eta))=\eta(s)=\gamma_q(s+\theta_{i+1}(x_2)).
\end{equation}
Since $\ell(\eta)>0$, the two complete geodesics
appearing in \eqref{eq:one-circle} have
the same position and velocity at an interior point
of this interval. By the uniqueness of geodesics,
we obtain
\[
\gamma_p(s+\theta_i(x_1)-\ell(\eta))
=\gamma_q(s+\theta_{i+1}(x_2))
\quad\text{for all }s\in\mathbb R.
\]
Setting $t=s+\theta_i(x_1)-\ell(\eta)$ and recalling
that $s_0=\ell(\eta)+\theta_{i+1}(x_2)-\theta_i(x_1)$,
we obtain
\begin{equation}\label{eqfin}
	\gamma_p(t)=\gamma_q(t+s_0)
	\quad\text{for all }t\in\mathbb R.
\end{equation}

Finally, we show that $s_0>0$ and $p\neq q$.
Suppose first that $s_0=0$. Then the above identity
yields $\gamma_p(0)=\gamma_q(0)$, or equivalently,
$f(p)=f(q)$.
Since $f$ is an embedding, we obtain $p=q$.
It follows from \eqref{eq:normal-PQ} and the strict
ordering of the focal angles that
\(\theta_{i+1}(x_2)-\theta_i(x_1)
=\theta_{i+1}(p)-\theta_i(p)>0.\)
Together with $\ell(\eta)>0$, this implies that
\[
s_0=\ell(\eta)+\theta_{i+1}(x_2)-\theta_i(x_1)>0,
\]
which is a contradiction. Therefore $s_0>0$.
Next, assume that $p=q$.
The identity \eqref{eqfin} then becomes
$\gamma_p(t)=\gamma_p(t+s_0)$ for all $t\in\mathbb R$.
Thus $s_0\geq2\pi$.
On the other hand, by \eqref{eq:D-bound} and
$\delta\leq\pi/g$, we have
\(s_0\leq2\delta\leq\frac{2\pi}{g}<2\pi,\)
where the last inequality uses $g\geq2$.
This is a contradiction. Therefore $p\neq q$, and the proof is complete.
\end{proof}
\begin{remark}
	In the isoparametric case, $\delta=\pi/g$, and the
	reflections in consecutive focal points generate
	a rotation of angle $2\pi/g$ along each normal
	geodesic.
	Consequently, for every $p\in M$, there exists
	$q\in M$, distinct from $p$, such that
	\[
	\gamma_p(t)=\gamma_q(t+2\delta),
	\qquad t\in\mathbb R.
	\]
	Lemma~\ref{prop:pair} establishes an analogous
	property for compact embedded proper Dupin
	hypersurfaces.
\end{remark}

\section{Proof of the main theorem}\label{sec4}

\begin{proof}[Proof of Theorem~\ref{thm:main}]
	By Lemma~\ref{prop:pair}, there exist distinct points
	$x_1,x_2\in M$ and a constant $s_0$ satisfying
	\eqref{eq:pair}. For each $j=1,\ldots,g$,
	it follows from \eqref{eq:interval-distance} and
	\eqref{eq:pair} that
	\begin{equation}\label{thmeq1}
		\begin{aligned}
			|\theta_{j+1}(x_2)-\theta_j(x_1)|
			&\leq\rho(\gamma_{x_1}(\theta_j(x_1)),\gamma_{x_2}(\theta_{j+1}(x_2)))\\
			&=\rho(\gamma_{x_2}(\theta_j(x_1)+s_0),\gamma_{x_2}(\theta_{j+1}(x_2)))\\
			&\leq|\theta_j(x_1)+s_0-\theta_{j+1}(x_2)|,
		\end{aligned}
	\end{equation}
	where the last inequality follows from the unit-speed
	parametrization of $\gamma_{x_2}$.
	Squaring \eqref{thmeq1} and using $s_0>0$, we obtain
	$\theta_{j+1}(x_2)-\theta_j(x_1)\leq s_0/2$. By the definition of $\delta$
	and the estimate $s_0\leq2\delta$, we have
	\begin{equation}\label{eq:chain}
		\theta_j(x_2)+\delta
		\leq\theta_{j+1}(x_2)
		\leq\theta_j(x_1)+s_0/2
		\leq\theta_j(x_1)+\delta
	\end{equation}
	for every $j=1,\ldots,g$.
	In particular, $\theta_j(x_2)\leq\theta_j(x_1)$,
	and hence $\mu_j(x_2)\geq\mu_j(x_1)$ for
	every $j$.
	The strict monotonicity of $\mathcal H$ and
	\eqref{eq:curvature-relation} imply that
	$\mu_j(x_2)=\mu_j(x_1)$, or equivalently,
	$\theta_j(x_2)=\theta_j(x_1)$ for every $j$.
	
Consequently, all the inequalities in
	\eqref{eq:chain} are equalities. Thus we have
	$\theta_{j+1}(x_2)-\theta_j(x_2)=\delta$.
	Summing over $j$ and using \eqref{eq:sumgaps},
	we obtain $g\delta=\pi$.
	Since $\delta$ is the minimum of all consecutive
	focal angle differences and their sum at each
	point is $\pi$, we have
	$\theta_{j+1}(x)-\theta_j(x)=\pi/g$ for every
	$x\in M$ and $1\leq j\leq g$. Thus
	\begin{equation}\label{eq:spacing}
		\theta_j(x)=\theta_1(x)+\frac{(j-1)\pi}{g},
		\quad 1\leq j\leq g.
	\end{equation}
	By \eqref{eq:spacing} and the Dupin condition
	\eqref{eq:dupin-trace}, we have
	$d\theta_1|_{T_j}=d\theta_j|_{T_j}=0$ for every $j$.
	Since $TM=T_1\oplus\cdots\oplus T_g$, it follows
	that $d\theta_1=0$. The connectedness of $M$
	implies that $\theta_1$ is constant, and hence
	all principal curvatures are constant.
	Thus $M$ is isoparametric.
\end{proof}

\section*{Declaration of AI use}
AI was used as an auxiliary tool during the preparation
and revision of this manuscript. All mathematical
arguments have been carefully verified by the authors.

\end{document}